\documentclass{article}

\usepackage[utf8]{inputenc}
\usepackage[T1]{fontenc}
\usepackage[english]{babel}
\usepackage{amsmath,amssymb,amsthm,mathtools}
\usepackage{tikz-cd}
\usepackage{graphicx} 
\usepackage[margin=1.in]{geometry}
\usepackage[shortlabels]{enumitem}
\usepackage{todonotes}
\usepackage[bibstyle=numeric, backend=biber, sorting=none, citestyle=numeric-comp, giveninits,url=false,maxbibnames=5]{biblatex} 
\usepackage{csquotes}\MakeOuterQuote"
\usepackage{soul}\setstcolor{red}
\usepackage[colorlinks,citecolor=blue,linkcolor=blue]{hyperref}
\usepackage[capitalize]{cleveref}
\usepackage{comment}
\usepackage{booktabs}

\DeclareUnicodeCharacter{0141}{\Lbar{}}

\newtheorem{theorem}{Theorem}
\newtheorem{lemma}[theorem]{Lemma}
\newtheorem{corollary}[theorem]{Corollary}
\newtheorem{proposition}[theorem]{Proposition}

\newtheorem{introtheorem}{Theorem} 

\theoremstyle{definition}

\newtheorem*{problem*}{Problem}
\newtheorem*{assumption*}{Assumption}

\newtheorem{remark}[theorem]{Remark}
\newtheorem*{warning*}{Warning}

\definecolor{rustorange}{RGB}{183,77,43}

\newcommand{\ip}[2]{( #1,#2)}

\newcommand{\ket}[1]{|#1\rangle}

\DeclareMathOperator{\supp}{supp}
\newcommand{\norm}[1]{\lVert #1\rVert}

\newcommand{\ox}{\otimes}
\newcommand{\mc}{\mathcal}
\newcommand{\eps}{\varepsilon}
\newcommand{\III}{{\mathrm{III}}}

\newcommand{\I}{{\mathrm{I}}}

\DeclareMathOperator{\Tr}{Tr}

\newcommand{\Mat}{\mathrm{Mat}}

\newcommand{\hide}[1]{}

\def\CC{{\mathbb C}}

\def\H{{\mc H}}

\renewcommand{\S}{\mathcal{S}}
\def\U{{\mc U}}

\def\RR{{\mathbb R}}

\def\NN{{\mathbb N}}

\renewcommand{\Im}{\mathop{\mathrm{Im}}}
\renewcommand{\Re}{\mathop{mathrm{Re}}}

\newcommand{\placeholder}[0]{{\,\cdot\,}}

\renewcommand{\Re}{\mathrm{Re}}

\newcommand{\Lbar}{\L{}}

\usetikzlibrary{patterns,positioning,arrows.meta,decorations.pathreplacing,
                decorations.pathmorphing,fit,calc}
\definecolor{Acol}{RGB}{190,206,190}
\definecolor{Adark}{RGB}{62,102,76}
\definecolor{Bcol}{RGB}{255,229,201}
\definecolor{Bdark}{RGB}{198,116,54}
\definecolor{Gapcol}{RGB}{228,228,233}
\definecolor{Gapdark}{RGB}{112,112,124}

\title{\vspace{-2.0cm}Approximate unitary equivalence of normal states
}
\author{
Roberto Longo$^{1}$, Lauritz van Luijk$^{2,3}$, Alexander Stottmeister$^{4}$, and Henrik Wilming$^{4}$
}

\date{
{\small
$^1$Department of Mathematics, University of Rome Tor Vergata, Via della Ricerca Scientifica, 1 - 00133 Rome, Italy\\[2pt]
$^2$Perimeter Institute for Theoretical Physics, Waterloo, Ontario, Canada\\[2pt]
$^3$Institute for Quantum Computing, Waterloo, Ontario, Canada\\[2pt]
$^4$Leibniz Universität Hannover, Institut für Theoretische Physik, Appelstraße 2, 30167 Hannover, Germany}\\[11pt]
\today}

\begin{document}

\maketitle

\begin{abstract}
A classical theorem by Connes and Størmer shows that, for every pair of normal states $\varphi,\psi$ of a factor $M$ of type $\III_1$, $\varphi$ is approximately equal to $\psi$ in norm modulo inner automorphisms. 
We prove here a stronger result. Assuming for simplicity that $\varphi$ and $\psi$ are faithful, $\varphi$ and $\psi$ are approximately equal in order modulo inner automorphisms. This implies that $\varphi$ and $\psi$ are also approximately equal in relative entropy, and in fidelity, modulo inner automorphisms. Indeed, all these notions of approximate equivalence coincide for every pair of normal states of an arbitrary von Neumann algebra.
Among various applications, we provide a new commutant supremum formula for the relative entropy where the modular operator, but not the relative modular operator, appears.
Moreover, we show that if embezzlement of entanglement is possible up to vanishing norm error, then it is also possible exactly with arbitrarily high success probability.
\end{abstract}

\tableofcontents

\section{Introduction}\label{sec:intro}
One of the most remarkable peculiarities of a $\mathrm{III}_1$ factor is provided by
the Connes--St{\o}rmer transitivity theorem: all normal states are approximately unitarily equivalent in the
predual norm \cite{connes_homogeneity_1978,ando_ultraproducts_2014}. Connes and Takesaki conjectured an even stronger form for faithful states,
 in which one inner perturbation of the first state approximates arbitrarily well in order the second state \cite[Section II.4]{connesFlowWeightsFactors1977}.
In this paper, we prove a local version of this conjecture, applicable to any von Neumann algebra $M$ (we write $u\varphi u^* (x) = \varphi(u^* x u)$):
\begin{introtheorem}[See \cref{thm:main}] \label{thm:A} Let $\varphi,\psi$ be normal states on a von Neumann algebra $M$. The following are equivalent:
\begin{enumerate}
\item For any $\eps>0$ there exists a unitary $u\in M$ such that $\norm{u\varphi u^* - \psi}<\eps$.
\item For any $\eps>0$ there exists a partial isometry $u$ such that $uu^* = \supp \psi, u^* u = \supp\varphi$ and
\begin{align}
    (1-\eps) \psi \leq u\varphi u^* \leq (1+\eps)\psi.
\end{align}
\end{enumerate}
\end{introtheorem}
It follows from this result that approximate unitary equivalence in norm and in fidelity, and approximate equivalence in relative entropy and in order by partial isometries are all equivalent.
In particular, since any two states on a type $\III_1$ factor are approximately unitarily equivalent in norm, the conjecture of Connes and Takesaki follows.\footnote{It has been known that certain $\sigma$-finite, but necessarily non-separable, $\III_{1}$ factors exist that exhibit an even stronger form of state space homogeneity \cite[Thm.~4.20]{ando_ultraproducts_2014} (see also \cite[Rem.~2.7]{marrakchi_ergodic_2024}): These factors have a strictly homogeneous state space, i.e., any pair of faithful normal states is exactly unitarily equivalent.}

The equivalence between approximate unitary equivalence in norm and in order is rather surprising, since closeness in order is a much stronger condition than closeness in norm. 

We provide several applications of our result:
Applied to the commutant, the order theorem allows the commutant
relative entropy to be made arbitrarily small while the prescribed
state on $M$ is held fixed. 
This allows us to show: 
\begin{introtheorem}[Informal, see \cref{thm:commutant-sup}] \label{thm:B}
    Suppose that $M$ is a von Neumann algebra on a Hilbert space $\H$ and $\Phi,\Omega \in \H$ be cyclic-separating unit vectors whose induced states $\varphi,\omega$ on $M$, respectively, are approximately unitarily equivalent. Then
    \begin{align}
        S(\varphi\|\omega) =  \sup_{v\in\mathcal U(M')} -(v\Phi, \log\Delta_\Omega v\Phi), 
    \end{align}
    where $\Delta_\Omega$ is the modular operator of $(M,\Omega)$ and $S$ denotes Araki's relative entropy.
\end{introtheorem}
In particular, the hypothesis of the theorem is fulfilled for any two unit vectors if $M$ is a type $\III_1$ factor. 
A second consequence of our main result is in the context of quantum field theory.
Recently, it was shown that  the approximate order equivalence provides a natural entropy/energy Bekenstein-type bound
in Quantum Field Theory for approximately local charged states \cite[Remark~3.6, Eq.~(51)]{hollandsBekensteinBoundApproximately2026}.

 We also answer negatively a question raised by Takesaki \cite{takesakiNonCommutativeIntegration2012a}: there exists no superfaithful state, namely a normal, faithful state $\varphi$ such that every state dominated by a multiple of $\varphi$ is faithful.

Our final application is in the context of quantum information theory, in particular for embezzlement of entanglement.
A unit vector $\Omega\in \H$ is an embezzling state relative to a von Neumann algebra $A$ and a subalgebra of its commutant $B\subseteq A'$
if for any $n\in \NN$, any unit vector $\Psi\in \CC^n \otimes \CC^n$ and any $\eps>0$ there exist unitaries $u\in A\ox \Mat_{n}(\CC)\ox 1, v\in B\ox 1\ox \Mat_{n}(\CC)$ such that
\begin{align}
    \norm{uv (\Omega\ox \Phi_0) - \Omega\ox \Psi} < \eps,
\end{align}
where $\Phi_0 = \Phi_{0,A}\ox \Phi_{0,B} \in \CC^n \otimes \CC^n$ is an arbitrary product unit vector and $\Mat_{n}(\CC)$ denote the $n\times n$ complex matrices. 
The operational interpretation of an embezzling state is one from which one can "take out" any amount of entanglement via local unitary operations, while perturbing the embezzling state arbitrarily little. 
Our main theorem implies that the operational interpretation of embezzling vectors can be strengthened significantly in the case $B=A'$.
For any sufficiently small $\eps>0$ there are Kraus operators $k\in A \otimes \Mat_n(\CC) \ox 1,k'\in B\ox1\ox \Mat_n(\CC)$ such that
\begin{align}
kk' (\Omega\ox \Phi_0) = (1-\eps)^{\frac{1}{2}} (\Omega\ox \Psi).
\end{align}
In other words, there exist local, binary quantum instruments on $A$ and $B$ that prepare the state $\Omega\ox \Psi$ \emph{exactly} from $\Omega\ox\Phi_0$ with probability at least $1-\eps$ and this successful preparation is "heralded", i.e., can be signalled.

Let us also briefly comment on aspects of the proof of Theorems \ref{thm:A} and \ref{thm:B} and their relation to the original proof of the state space homogeneity by Connes and Størmer \cite{connes_homogeneity_1978}. The latter prominently features the skew information introduced by Wigner and Yanase \cite{wigner_information_1963} (see also \cite{wigner_positive_1964,lieb_convex_1973}). In type $\I$ von Neumann algebras, the skew information is defined as $I(\psi,a)=-\frac12\Tr([\rho^{\frac{1}{2}},a]^{2}) = \Tr(\rho a^{2})-\Tr(\rho^{\frac{1}{2}}a\rho^{\frac{1}{2}}a)$, where $\rho$ is the density operator corresponding to $\psi$. In general von Neumann algebras, it can be expressed as $I(\psi,a) = \tfrac{1}{2}\norm{a\Psi-\Psi a}^{2} = \psi(a^2)-\norm{\Delta^{\frac{1}{4}}a\Psi}^{2}$. 
Here, $\Psi$ is a vector representative in the standard representation, and $a\mapsto \Psi a=Ja^{*}J\Psi$ is the right multiplication obtained from the modular conjugation $J$. 
Note that the unitary orbit of the vector representative $\Psi$ of a normal state $\psi$ is precisely infinitesimally generated by $H_{a}=a-JaJ$ for self-adjoint $a=a^{*}$, i.e., $e^{it(a-JaJ)}\Psi = e^{ita}\Psi e^{-ita}$, and we have $\norm{H_{a}\Psi}^{2}=2I(\psi,a)$.
While the skew information is used by Connes and Størmer to control the Hilbert-space norm distance between the unitary orbits of two vectors $\Phi,\Psi$ in the natural cone \cite[Prop.~1]{connes_homogeneity_1978}, it is insufficient to control their distance in order. In our proof, the skew information also enters in Lemmas \ref{lem:smooth}, \ref{lem:log_cut}, \ref{lem:unitary_correction}, but only to obtain control of the Hilbert-space norm distance of the unitary, which achieves the order closeness of two (faithful) states, to the unitary that achieves their closeness in norm.

This extends and strengthens Ando–Goldbring \cite[Prop.~3.8]{andoModelTheoryConnes2026} by giving an approximating unitary with explicit error bound.

\paragraph{Notations and conventions}\label{sec:notation}
For a von Neumann algebra $M$, we denote by $\U(M)$ its unitary group, by $M_{+}$ its positive cone, and by $\S_{*}(M)$ its normal state space.
Given a faithful $\psi\in\S_{*}(M)$, $M$ is faithfully represented on the GNS Hilbert space $\H = \H_{\psi}$, with cyclic and
separating unit vector $\Psi$, such that $\psi(x)=\ip{\Psi}{x\Psi}$ for $x\in M$.\footnote{We will not distinguish between $M$ and its representation on $\H$ unless necessary.} Let $J=J_{\psi}$ and $\Delta=\Delta_{\psi}$ be the modular conjugation and
the modular operator associated with $\psi$, and $\sigma_t(x)=\Delta^{it}x\Delta^{-it}$ its modular flow. We will also freely use the following facts (see, for example, \cite[Ch.~10]{stratila_lectures_2019}):
\begin{align}\label{eq:tomita}
\begin{gathered}
 J\Psi=\Psi,\qquad \Delta\Psi=\Psi,\qquad JMJ=M',\qquad \sigma_t(M)=M,\\
 c\Psi\in D(\Delta^{\frac{1}{2}})\quad\text{and}\quad J\Delta^{\frac{1}{2}}c\Psi=c^*\Psi\qquad \text{for} \quad c\in M.
\end{gathered}
\end{align}
For $c\in M$, its right action on $\H$ is defined by $R_{c}=Jc^*J\in M'$, which we also denote by $\zeta c = R_c\zeta$ for $\zeta\in\H$. For $a=a^{*}\in M$, the operator $R_{a}=R_{a}^{*}$, $e^{iR_a}=R_{e^{ia}}$, and by \eqref{eq:tomita}, we have
\begin{align}\label{eq:commutator}
 \Psi a=Ja\Psi=\Delta^{\frac{1}{2}}a\Psi,\qquad \implies \qquad a\Psi-\Psi a=(1-\Delta^{\frac{1}{2}})a\Psi .
\end{align}
$\Delta$ is positive, self-adjoint, and injective. We consider functions of $\Delta$ in the Borel functional calculus, i.e., for a bounded Borel function $f$ on $(0,\infty)$, $\norm{f(\Delta)}\le\norm{f}_{\infty}$ and $\ip{\eta}{f(\Delta)\zeta}=\int f\,d\mu_{\eta,\zeta}$, where $\mu_{\eta,\zeta}$ is a complex measure of total variation at most
$\norm\eta\norm\zeta$. Given two Borel functions $f,g$ such that $g$ and $f\cdot g$ are bounded, we have $g(\Delta)\zeta\in D(f(\Delta))$ and
$f(\Delta)g(\Delta)\zeta=(f\cdot g)(\Delta)\zeta$ for all $\zeta\in\H$, while $g(\Delta)f(\Delta)\zeta=(f\cdot g)(\Delta)\zeta$ for
$\zeta\in D(f(\Delta))$ (see, for example, \cite[Ch.~9]{stratila_lectures_2019}). 

For a bounded operator $T$ on $\H$, we denote its real and imaginary part by $\Re T=\tfrac{1}{2}(T+T^{*})$ and $\Im T=\tfrac{1}{2i}(T-T^{*})$ respectively.

\section{Preliminaries on distance measures}
Since our main theorem is stated in terms of various state-distance measures, let us first recall some of their definitions and properties. 
We denote Araki's relative entropy of two normal states $\psi,\varphi$ on a von Neumann algebra $M$ by $S(\varphi\|\psi)$ and define the max-relative entropy as
\begin{align}
    S_{\max}(\varphi\|\psi) := \min \{ \lambda\geq 0 :  \varphi \leq e^\lambda \psi \}
\end{align}
with the convention that $S_{\max}(\varphi\|\psi) = +\infty$ if the set on the right hand side is empty.
Monotonicity of $S$ in its second argument implies that $S_{\max}$ upper bounds the relative entropy: $S(\varphi\|\psi) \leq S_{\max}(\varphi\|\psi)$. 

Pinsker's inequality \cite[Thm.~5.5]{ohya_quantum_1993} states that for any two normal states on a von Neumann algebra we have 
\begin{align}\label{eq:pinsker}
    \norm{\psi-\varphi}^2 \leq 2 S(\varphi\|\psi).
\end{align}

If $M$ is represented on $\H$ and $\Psi,\Phi\in\H$ are unit vectors we walso write $S(\Phi\|\Psi)_M := S(\varphi\|\psi)$, where $\varphi,\psi$ are the induced states on $M$. 
The fidelity between two states $\varphi,\psi$ on $M$ is defined as follows: Assume that $M$ is faithfully represented on $\H$ and let $\Phi,\Psi \in \H$ be unit vectors inducing $\varphi,\psi$, respectively. We define the fidelity as
\begin{align}
    F(\varphi,\psi) := \sup_{u\in \U(M')} |\ip \Phi{u\Psi}|^2.
\end{align}
By Uhlmann's theorem, this quantity is independent of the representation. See \cite[Sec.~4.7]{luijk_entanglement_2025} for a discussion of this point.
The Fuchs-van de Graaf inequality \cite{fuchs_cryptographic_1999} states that
\begin{align}\label{eq:FvdG}
    1 - F(\varphi,\psi)^{\frac{1}{2}} \leq \tfrac{1}{2}\norm{\varphi-\psi} \leq (1- F(\varphi,\psi))^{\frac{1}{2}}.
\end{align}
It was originally proven in the finite-dimensional setting. 
A proof for general von Neumann algebras can be found in \cite[Sec.~4.7]{luijk_entanglement_2025}.%
\footnote{The statements in \cite{luijk_entanglement_2025} referring to the fidelity and the Fuchs-van de Graaf inequality assume that $M$ is represented on a separable Hilbert space, but the proofs carry over to the general case verbatim.}

\section{Approximate unitary equivalence of normal states}

In this section, we prove our main theorem, which shows that approximate unitary equivalence of (faithful) normal states in norm, fidelity, relative entropy, and order coincide.\footnote{This list can be extended to $\alpha$-$z$-Rényi divergences by your favourite AI companion \cite[Ch.~3]{hiai_quantum_2021}.}

\begin{theorem}\label{thm:main}
Given two normal states $\varphi,\psi$ on a von Neumann algebra $M$, the following are equivalent:
\begin{itemize}
\item[(a)] $\inf_{u\in\U(M)}\norm{u\varphi u^*-\psi}=0$,
\item[(b)] $\sup_{u\in\U(M)}F(u\varphi u^*,\psi)=1$,
\item[(c)] For every $\eps>0$ there is a partial isometry $u\in M$ with $uu^* = \supp \psi, u^*u = \supp \varphi$ such that $S(u\varphi u^* \|\psi) < \eps$.
\item[(d)] For every $\eps>0$ there is a partial isometry $u\in M$ with $uu^* = \supp \psi, u^*u = \supp\varphi$ such that $e^{-\eps}\psi \le u\varphi u^* \le e^{\eps}\psi$.
\end{itemize}
\end{theorem}

Because of the state space homogeneity of type $\III_{1}$ factors due to Connes and Størmer \cite{connes_homogeneity_1978}, as well as Ando, Haagerup, and Størmer \cite{haagerup_equivalence_1990, ando_ultraproducts_2014,connesDiametersStateSpaces1985}, we immediately obtain the following corollary.

\begin{corollary}\label{cor:order_hom}
For a factor $M$, the following are equivalent:
\begin{itemize}
\item[(a)] $M$ has type $\I_{1}$ or $\III_1$,
\item[(b)] For any pair $\varphi,\psi$ of normal states, and every $\varepsilon>0$
there is a partial isometry $u\in M$ with $uu^*=\supp\psi$, $u^*u=\supp\varphi$ such that  $e^{-\varepsilon}\psi\le u \varphi u^{*} \le e^{\varepsilon}\psi$.
\end{itemize}
\end{corollary}

\begin{remark}\label{rem:sigma_fin}
    Theorem \ref{thm:main} (Corollary \ref{cor:order_hom}) holds for arbitrary normal states on general von Neumann algebras (factors). We can reduce the proof to faithful states on $\sigma$-finite von Neumann algebras as follows:
    Let $s(\psi)=\supp \psi$ be the support projection of $\psi$. Then the corner $s(\psi) M s(\psi)$ is $\sigma$-finite.
    By \cite[Lem.~2.3]{haagerup_equivalence_1990}, approximate unitary equivalence of $\psi$ and $\varphi$ in norm implies Murray-von Neumann equivalence of their supports.
    Thus, there exists a partial isometry $v\in M$ with $vv^* = s(\psi), v^* v = s(\varphi)$ and both $\psi$ and $v\varphi v^*$ are faithful on $s(\psi)Ms(\psi)$. Moreover, if $v\varphi v^*$ and $\psi$ are approximately unitary equivalent in norm on this corner, $\varphi$ and $\psi$ are approximately unitarily equivalent in norm on $M$, since we can approximate the partial isometry $v$ by a unitary (see for, for example, \cite[Lem.~2.4]{haagerup_equivalence_1990}).
\end{remark}

Because of the previous remark, we assume that $M$ is a $\sigma$-finite von Neumann algebra on a Hilbert space $\H$, $\psi$ and $\varphi$ are faithful states on $M$, and $\psi$ is represented by a cyclic-separating vector $\Psi\in \H$ for the remainder of the section.
Before coming to the proof of the main theorem, we collect some auxiliary results.

\begin{lemma}\label{lem:first}
Let $b=b^*\in M$ and suppose that $\Delta^{\frac{1}{2}}b\Psi=c\Psi$ for some $c\in M$. Then
\begin{align}\label{eq:first}
e^{-2|r|\norm{\Im c}}\psi\le e^{-irb}\psi e^{irb} \le e^{2|r|\norm{\Im c}}\psi
\end{align}
for all $r\in\RR$.
\end{lemma}
\begin{proof}
Invoking \eqref{eq:tomita}, we have
\begin{align*}
b \Psi & = k \Psi
\end{align*}
for $k=JcJ\in M'$ and $\Im  k=-J(\Im  c)J$. We put $\tfrac{s}{2} = \norm{\Im k}=\norm{\Im c}$, and $\eta=x^{\frac{1}{2}}\Psi$ for $x\in M_{+}$. It follows that
\begin{align*}
 \psi(i[b,x]) & = 2\ip{\eta}{(\Im k)\eta},
\end{align*}
because $k\in M'$. Now, we consider the function $F_{x}(r)=(e^{-irb}\psi e^{irb})(x)$ of $r\in\RR$. Since $b$ is bounded, the unitary one-parameter group $r\mapsto e^{irb}$ is norm differentiable, and we have $F_{x}'(r)=(e^{-irb}\psi e^{irb})(i[b,x])$.
Thus, we find $(e^{\pm s\cdot}F_{x})'(r)=(e^{-irb}\psi e^{irb})(i[b,x]\pm s x)$, and since $x_{r} = e^{irb}x e^{-irb}\in M_{+}$, this implies that
\begin{align*}
(e^{\pm s\cdot}F_{x})'(r) & = e^{\pm s\cdot}2\ip{\eta_{r}}{(\Im k \pm \tfrac{s}{2})\eta_{r}},
\end{align*}
where $\eta_{r} = x_{r}^{\frac{1}{2}}\Psi$. It follows that $e^{-s\cdot}F_{x}$ is nonincreasing and $e^{s\cdot}F_{x}$ nondecreasing, i.e., $e^{-sr}F_{x}(r)\leq F_{x}(0)\leq e^{sr}F_{x}(r)$ for $r\ge0$ and $e^{sr}F_{x}(r)\leq F_{x}(0)\leq e^{-sr}F_{x}(r)$ for $r\le0$, which yields the claim since $x\in M_{+}$ was arbitrary.
\end{proof}

Next, we collect some facts regarding smoothing of arbitrary elements $x\in M$ along the modular flow \cite[Sec.~3]{pedersen_radon-nikodym_1973}:\\

For $f\in L^{1}(\RR)$ and $x\in M$, we denote by $\sigma_f(x)\in M$ be the bounded operator defined by
\begin{align}\label{eq:mff}
\ip{\eta}{\sigma_f(x)\zeta} & =\int f(t)\ip{\eta}{\sigma_t(x)\zeta}\,dt
\end{align}
for all $\eta,\zeta\in H$, which satifies $\norm{\sigma_f(x)}\le\norm f_1\norm x$, $\sigma_f(x)^{*}=\sigma_{\bar f}(x^{*})$, and
\begin{align}\label{eq:f_multiplier}
 \sigma_f(x)\Psi & =\check f(\Delta)\,x\Psi, &  \check f(\lambda) & :=\int_{\RR} f(t)\lambda^{it}\,dt\quad\text{for}\quad\lambda>0,
\end{align}
because of $\Delta^{-it}\Psi=\Psi$ and Fubini's theorem.\\

For the next lemma, we need the following basic observation: Given a Gaussian of width $T>0$, i.e., $f_{T}(t)=\tfrac{1}{T\sqrt\pi}e^{-(\frac{t}{T})^2}$, we consider its complex modulation $f_{T,+}(t):=f_{T}(t+\tfrac{i}{2})=e^{(\frac{1}{2T})^{2}}e^{-i\frac{t}{T^{2}}}f_{T}(t)$.\footnote{Note that $f_{T},f_{T,+}\in L^{1}(\RR)$.} Then,
\begin{align}\label{eq:fft}
\check{f}_{T}(\lambda) & = e^{-\left(\tfrac{T\log\lambda}{2}\right)^{2}}, & \check{f}_{T,+}(\lambda) & = e^{(\frac{1}{2T})^{2}}e^{-\left(\tfrac{T\log\lambda-T^{-1}}{2}\right)^{2}}=\lambda^{\frac{1}{2}}\,\check{f}_{T}(\lambda).
\end{align}

\begin{lemma}\label{lem:smooth}
For $a=a^{*}\in M$ and $T>0$, the elements $b=\sigma_{f_{T}}(a)$ and $c=\sigma_{f_{T,+}}(a)$ satisfy the assumptions of Lemma \ref{lem:first}, and we have
\begin{itemize}
\item[(a)] $\norm{\Im c}\le\norm a\,\tfrac{1}{T\sqrt\pi}e^{(\frac{1}{2T})^2}$,
\item[(b)] $\norm{(b-a)\Psi}\le(1+T)\,\norm{a\Psi-\Psi a}$.
\end{itemize}
\end{lemma}
\begin{proof}
By the Borel functional calculus and \eqref{eq:f_multiplier} and \eqref{eq:fft}, it follows that $b$ and $c$ satisfy the assumptions of Lemma \ref{lem:first}.

(a) follows from $|\Im f_{T,+}(t)| = e^{(\frac{1}{2T})^{2}} f_{T}(t)|\sin(\tfrac{t}{T^{2}})| \leq e^{(\frac{1}{2T})^{2}}\tfrac{|t|}{T^{2}}f_{T}(t)$ which yields $\norm{\Im f_{T,+}}_{1}\leq\tfrac{1}{T\sqrt\pi}e^{(\frac{1}{2T})^2}$.

To show (b), we observe that
\begin{align*}
a\Psi-\Psi a & = (1-\Delta^{\frac{1}{2}})a\Psi, & (b-a)\Psi & = (\check{f}_{T}(\Delta)-1)a\Psi.
\end{align*}
Thus, we may write
\begin{align*}
(b-a)\Psi & = m_{T}(\Delta)(a\Psi-\Psi a), & m_{T}(\lambda) & = \left\{\begin{matrix}\tfrac{\check{f}_{T}(\lambda)-1}{1-\lambda^{\frac{1}{2}}} & \lambda\neq1 \\ 0 & \lambda = 1 \end{matrix}\right.,
\end{align*}
and we need to show that $|m_{T}|\leq1+T$. To see this, we first observe that for $\lambda=e^{l}$, we have
\begin{align*}
|\check{f}_{T}(e^{l})-1| & = 1- e^{-(\frac{Tl}{2})^{2}} \leq \min\{1,(\tfrac{Tl}{2})^{2}\},
\end{align*}
by convexity of the exponential function, i.e., $e^{-x}\ge 1-x$ for $x\geq0$. Moreover, for $l>0$, we have $|1-e^{\frac{l}{2}}|^{-1}\leq\tfrac{2}{l}$, while for $l<0$, we have $|1-e^{\frac{l}{2}}|^{-1}=1+(e^{\frac{|l|}{2}}-1)^{-1}\leq1+\tfrac{2}{|l|}$, which implies the claim.
\end{proof}

The next lemma shows that we can choose a logarithm $a\in M$ of a unitary $u\in\U(M)$ such that the norm difference between the left and right action of $a$ on the cyclic and separating vector $\Psi$ can be controlled by that of $u$. The technique is essentially following ideas of Connes and Størmer \cite[Prop.~1 \& Thm.~2]{connes_homogeneity_1978}

\begin{lemma}\label{lem:log_cut}
For every $u\in\U(M)$ there are $\theta\in[0,2\pi)$ and $a=a^{*}\in M$ such that
\begin{align}\label{eq:log_u}
 \norm{a} & \le\pi, & u & = e^{i\theta}e^{ia}, & \norm{a\Psi-\Psi a}^2 & \le2\pi\,\norm{u\Psi-\Psi u}.
\end{align}
\end{lemma}
\begin{proof}
Again, using the Borel functional calculus, we define $\tilde{a}=\arg u\in M$, where $\arg$ denotes the principal argument function. It follows that $\tilde{a}=\tilde{a}^{*}$, $\norm{\tilde{a}}\le\pi$, and $e^{i\tilde{a}}=u$. By \cite[Prop.~IX.1.20]{takesaki2} (see also \cite[Lem.~2.11]{haagerup_connes_1987}), there exists probability measure $\mu$ on $\RR^{2}$ such that
\begin{align}\label{eq:left_right}
    \norm{f(\tilde{a})\Psi-\Psi g(\tilde{a})}^{2} & = \int_{\RR^{2}}|f(x)-g(y)|^{2}d\mu(x,y),
\end{align}
for all bounded Borel functions $f,g$ on $\RR$. Since $\norm{\tilde{a}}\le\pi$, $\mu$ is supported on $[-\pi,\pi]^{\times2}\subset\RR^{2}$.

Now, for $\theta\in[0,2\pi)$, we consider the Borel function $f_{\theta}(x)=\arg(e^{i(x-\theta)})$ and put $a_{\theta}=f_{\theta}(\tilde{a})$, which satisfies $a_{\theta}=a_{\theta}^{*}$, $\norm{a_{\theta}}\le\pi$, and $e^{ia_{\theta}}=e^{-i\theta}u$. Using \eqref{eq:left_right}, we have
\begin{align} \nonumber
    \tfrac{1}{2\pi}\int_{0}^{2\pi}\norm{a_{\theta}\Psi-\Psi a_{\theta}}^{2}d\theta & = \tfrac{1}{2\pi}\int_{0}^{2\pi}\int_{\RR^{2}}|f_{\theta}(x)-f_{\theta}(y)|^{2}d\mu(x,y)d\theta \\ \label{eq:average}
    & = \int_{\RR^{2}}\tfrac{1}{2\pi}\int_{0}^{2\pi}|f_{\theta}(x)-f_{\theta}(y)|^{2}d\theta d\mu(x,y).
\end{align}
We can evaluate the inner integral in \eqref{eq:average} due to the following observation:

If $d\in[0,\pi]$ the angular distance between $e^{ix}$ and $e^{iy}$, then $\{\theta\ :\ |f_{\theta}(x)-f_{\theta}(y)|=2\pi-d\}$ has $\theta$-measure $d$ since this requires that the cut locus $e^{i(\theta-\pi)}$ is an element of the short arc connecting $x$ and $y$.\footnote{$f_\theta(x) = x-\theta$ for $\theta<x+\pi$ and $f_\theta(x) = 2\pi + x-\theta$ for $\theta>x+\pi$. Suppose $x>y$ w.l.o.g. Then $d = x-y$ if $x-y<\pi$ and $d = 2\pi - (x-y)$ if $x-y>\pi$.  
In the first case $|f_\theta(x)-f_\theta(y)|=2\pi - d$ if and only if $y < \theta-\pi < x$. In the second case we need $\theta-\pi > x$ or $\theta- \pi <y$.} 
Thus, we have
\begin{align}\label{eq:angular_bound}
    \tfrac{1}{2\pi}\int_{0}^{2\pi}|f_{\theta}(x)-f_{\theta}(y)|^{2}d\theta & = (1-\tfrac{d}{2\pi})d^{2}+\tfrac{d}{2\pi}(2\pi-d)^{2} = d(2\pi-d) \le 2\pi |e^{ix}-e^{iy}|,
\end{align}
since $|e^{ix}-e^{iy}|=2\sin(\tfrac{d}{2})$ and $\tfrac{d}{2}(\pi-\tfrac{d}{2})\le\pi\sin(\tfrac{d}{2})$ for $d\in[0,\pi]$. Inserting \eqref{eq:angular_bound} into \eqref{eq:average}, the claim follows from a single application of the Cauchy-Schwarz inequality and \eqref{eq:left_right},
\begin{align*}
    \tfrac{1}{2\pi}\int_{0}^{2\pi}\norm{a_{\theta}\Psi-\Psi a_{\theta}}^{2}d\theta & \le 2\pi\int_{\RR^{2}} |e^{ix}-e^{iy}|d\mu(x,y) \le 2\pi\left(\int_{\RR^{2}} |e^{ix}-e^{iy}|^{2}d\mu(x,y)\right)^{\frac{1}{2}} = 2\pi\norm{u\Psi-\Psi u},
\end{align*}
as well as the observation that there exists $\theta\in[0,2\pi)$ such that the integrand on the left-hand side does not exceed the average (we put $a = a_{\theta}$ for one such $\theta$).
\end{proof}
We are now in a position to prove the key lemma for Theorem \ref{thm:main}.

\begin{lemma}\label{lem:unitary_correction}
Given $s>0$ and $T=\max\{1,\tfrac{1}{s}2\sqrt\pi e^{\frac{1}{4}}\}$, for every $u\in\U(M)$ there is $v\in\U(M)$ with
\begin{align}\label{eq:unitary_correction}
 e^{-s}\psi & \leq v\psi v^{*} \leq e^{s}\psi, & \norm{(v-u)\Psi} & \le(3+T)\bigl(2\pi\norm{u\Psi-\Psi u}\bigr)^{\frac{1}{2}} \le \sqrt{2\pi}(3+T)\norm{u\psi u^{*}-\psi}^{\frac{1}{4}}.
\end{align}
\end{lemma}
\begin{proof}
For $u\in\U(M)$, we choose $a\in M$ and $\theta\in[0,2\pi)$ according to Lemma \ref{lem:log_cut}, and we define $b,c$ as in Lemma \ref{lem:smooth}. Putting $v=e^{i\theta}e^{ib}$, we have
\begin{align*}
e^{-2\norm{\Im c}}\psi & \le v\psi v^{*} \le e^{2\norm{\Im c}}\psi, & 2\norm{\Im c} \le 2\sqrt{\pi}e^{\frac{1}{4}}\tfrac{1}{T} \le s,
\end{align*}
by Lemma \ref{lem:first}, Lemma \ref{lem:smooth}(a), Lemma \ref{lem:log_cut}, and the assumption on $T$. This settles the first item.

For the second item, we observe
\begin{align*}
\norm{(v-u)\Psi} & = \norm{(e^{ib}-e^{ia})\Psi} \le \norm{(e^{ib}-e^{iR_{a}})\Psi} + \norm{(e^{iR_{a}}-e^{ia})\Psi} = \norm{(e^{i(b-R_{a})}-1)\Psi} + \norm{(e^{i(R_{a}-a)}-1)\Psi} \\
& \le \norm{b\Psi-\Psi a} + \norm{\Psi a - a\Psi} \le \norm{(b-a)\Psi} + 2\norm{a\Psi-\Psi a} \\
& \le (3+T)\norm{a\Psi-\Psi a}
\end{align*}
by Lemma \ref{lem:smooth}(b). Applying Lemma \ref{lem:log_cut} and the Araki-Powers-Størmer inequality \cite[Thm.~4(8)]{araki_properties_1974} (see also \cite[Lem.~4.1]{powers_free_1970}) to $\norm{u\Psi-\Psi u}=\norm{u\Psi u^{*}-\Psi}$ yields the claim.\footnote{We note that $u\Psi u^{*} = uJuJ\Psi$ is the positive-cone representative of $u\psi u^{*}$.}
\end{proof}

Before we finally turn to the proof of Theorem \ref{thm:main}, we isolate a limiting procedure based on Lemma \ref{lem:unitary_correction} to make the presentation less dense.

\begin{lemma}\label{lem:limit}
Given another faithful $\varphi\in\S_{*}(M)$ and $s\ge0$, and let $(u_{n})_{n\ge 1},(v_{n})_{n\ge0}\subset\U(M)$ such that
\begin{align}\label{eq:limit1}
& e^{-s}\psi \le v_{n}\psi v_{n}^{*} \le e^{s}\psi \textup{ for all } n, \\ \label{eq:limit2}
& \lim_{n}\norm{u_{n}\varphi u_{n}^{*}-\psi} = 0 , \\ \label{eq:limit3}
& \sum_{n\ge1}\norm{(u_{n+1}^{*}v_n-u_n^{*}v_{n-1})\Psi}<\infty .
\end{align}
Then, $w_{n}=u_{n+1}^*v_{n}$ converges strongly to a unitary $w\in\U(M)$, and $e^{-s}\varphi \le w \psi w^* \le e^{s}\varphi$.
\end{lemma}
\begin{proof}
Restating \eqref{eq:limit3} in terms of $(w_{n})_{n}$ gives $\sum_{n\ge 1}\norm{(w_{n}-w_{n-1})\Psi}<\infty$, which implies that the sequence of unit vectors $(w_{n}\Psi)_{n}$ is Cauchy and hence convergent. Given $x'\in M'$, the same holds true for $(w_{n}x'\Psi)_{n}$, and, because $\Psi$ is cyclic for $M'$, i.e., $\overline{M'\Psi}=\H$, and $\norm{w_{n}}=1$, we find that $(w_{n})_{n}$ converges strongly on $\H$. Thus, $w=\lim_{n}w_{n}\in M$ is an isometry. Now, for $x\in M_{+}$, we have
\begin{align*}
(w_{n}\psi w_{n}^{*})(x) = \psi(w_{n}^{*}xw_{n}) & = \norm{x^{\frac{1}{2}}w_{n}\Psi}^{2} \to \norm{x^{\frac{1}{2}}w\Psi}^{2} = \psi(w^{*}xw) = (w\psi w^{*})(x),
\end{align*}
and
\begin{align*}
\psi(w_{n}^{*}xw_{n}) & = (v_{n}\psi v_{n}^{*})(u_{n+1}xu_{n+1}^{*}) \implies e^{-s}(u_{n+1}^{*}\psi u_{n+1})(x) \le \psi(w_{n}^{*}xw_{n}) \le e^{s}(u_{n+1}^{*}\psi u_{n+1})(x).
\end{align*}
Thus, we have $e^{-s}\varphi(x) \le (w\psi w^{*})(x) \le e^{s}\varphi(x)$ because of \eqref{eq:limit2}. Choosing $x=1-ww^{*}$ implies that $w$ is unitary because $\varphi$ is faithful since
\begin{align*}
(w\psi w^{*})(1-ww^{*}) = 0 & \implies \varphi(1-ww^{*}) = 0,
\end{align*}
which yields the claim.
\end{proof}

\begin{proof}[Proof of Theorem \ref{thm:main}]
(a)$\iff$(b): This follows from the Fuchs-van de Graaf inequality \eqref{eq:FvdG}.

(c)$\implies$(a): 
By Pinsker's inequality \eqref{eq:pinsker} we find that for any $\eps>0$ there exists a unitary $u$ as in the statement of (c) such that $\norm{ u \varphi u^* - \psi} < 2\sqrt{\eps}$. 

(d)$\implies$(c): Given $\eps>0$, we have $S_{\max}(u\varphi u^{*}\|\psi)\le\eps$ for some unitary $u \in M$ by assumption.
But since $S(u\varphi u^{*}\|\psi)\leq S_{\max}(u\varphi u^{*}\|\psi)$, the result follows.

(a)$\implies$(d): 
Given $\eps>0$, we put $s_{n}=2^{-n}\eps$, $T_{n}=\max\{1,\tfrac{1}{s_{n}}2\sqrt\pi e^{\frac{1}{4}}\}$ $(\sim 2^{n})$, and $\delta_{n}=(\tfrac{2^{-n}}{\sqrt{2\pi}(3+T_{n})})^{4}$ $(\sim 2^{-8n})$ for $n\ge 0$.

By assumption, we find $u_{n}\in\U(M)$ with $\norm{u_{n}\varphi u_{n}^{*}-\psi}\le \tfrac{1}{2}\min\{\delta_{n},\delta_{n-1},2^{-n}\}$. If we put $\tilde{u}_{n} = u_{n+1}u_{n}^{*}$, we find $\tilde{u}_{n} \psi \tilde{u}_{n}^{*}-\psi = u_{n+1}(u_{n}^{*}\psi u_{n}-u_{n+1}^{*}\psi u_{n+1})u_{n+1}^{*}$, and thus
\begin{align*}
\norm{\tilde{u}_{n}\psi \tilde{u}_{n}^{*}-\psi} & \le \norm{u_{n}^{*}\psi u_{n}-u_{n+1}^{*}\psi u_{n+1}} \le \norm{u_{n}^{*}\psi u_{n}-\varphi} + \norm{u_{n+1}^{*}\psi u_{n+1}-\varphi} \le \delta_{n}.
\end{align*}

By Lemma \ref{lem:unitary_correction}, we find for every $\tilde{u}_{n}\in\U(M)$ with $\norm{\tilde{u}_{n}\psi \tilde{u}_{n}^{*}-\psi}\le\delta_{n}$ another unitary $\tilde{v}_{n}\in\U(M)$ such that $e^{-s_{n}}\psi \le \tilde{v}_{n}\psi \tilde{v}_{n}^{*} \le e^{s_{n}}\psi$ and $\norm{(\tilde{v}_{n}-\tilde{u}_{n})\Psi}\le 2^{-n}$.

Now, if we set $v_{0}=1$, $v_{n} = \tilde{v}_{n}v_{n-1}$ and $w_{n}=u_{n+1}^{*}v_{n}$, we can verify that the assumptions of Lemma \ref{lem:limit} hold with $s=\eps$: For \eqref{eq:limit1}, we note that
\begin{align*}
e^{-s_{n}} v_{n-1}^{*}\psi v_{n-1} & \le v_{n}^{*}\psi v_{n} \le e^{s_{n}} v_{n-1}^{*}\psi v_{n-1}
\end{align*}
since $v_{n}^{*}\psi v_{n}=v_{n-1}^{*}(\tilde{v}_{n}^{*}\psi \tilde{v}_{n})v_{n-1}$, which implies
\begin{align*}
e^{-\sum_{k=1}^{n}s_{k}} \psi & \le v_{n}^{*}\psi v_{n} \le e^{\sum_{k=1}^{n}s_{k}} \psi,
\end{align*}
but $\sum_{k=1}^{n}s_{k}<\eps$ for all $n$ and, thus,
\begin{align*}
e^{-\eps}\psi & \le v_{n}\psi v_{n}^{*} \le e^{-eps}\psi
\end{align*}
\eqref{eq:limit2} is satisfied by the choice of $(u_{n})_{n}$.
For \eqref{eq:limit3}, we observe that $u_{n+1}^{*}\tilde{u}_{n} = u_{n}^{*}$ and thus $w_{n}-w_{n-1} = u_{n+1}^{*}(\tilde{v}_{n}-\tilde{u}_{n})v_{n-1}$ which yields
\begin{align*}
\norm{(w_{n}-w_{n-1})\Psi}^{2} & = \norm{(u_{n+1}^{*}(\tilde{v}_{n}-\tilde{u}_{n})v_{n-1})\Psi}^{2} \\
& = (v_{n-1}\psi v_{n-1}^{*})((\tilde{v}_{n}-\tilde{u}_{n})^{*}(\tilde{v}_{n}-\tilde{u}_{n})) \\
& \leq e^{\eps}\norm{(\tilde{v}_{n}-\tilde{u}_{n})\Psi}^{2} \le e^{\eps}2^{-2n}.
\end{align*}
Thus, we obtain a unitary $u=w^{*}\in\U(M)$ such that $e^{-\eps}\psi \le u\varphi u^{*} \le e^{\eps}\psi$.
\end{proof}

\section{Applications}

\subsection{Bekenstein-type bounds}

Let \(B\) be a region in a local quantum field theory in the vacuum
representation, with vacuum vector \(\Omega\). Assume that the algebra
\(\mathcal A(B')\) of the causal complement is a type
\(\mathrm{III}_1\) factor. 
Let \(\Phi\) be a unit vector.
Denote the restrictions of $\Omega$ and $\Phi$ to $\mathcal A(B')$ by
\(\varphi'\) and \(\omega'\), respectively, and their restrictions to
\(\mathcal A(B)\) by \(\varphi\) and \(\omega\).

Given \(\varepsilon>0\), \cref{thm:main} gives a partial isometry \(u\in\mathcal A(B')\) such that $uu^* =\supp\omega'$, $u^*u = \supp \varphi'$
\[
 (1 - \varepsilon)\omega'
 \leq u\varphi' u^*
 \leq (1+\varepsilon)\omega'.
\]
This gives the
order bounds in \cite[Rem.~3.6, eq.~(51)]{hollandsBekensteinBoundApproximately2026}. 

Set \(\eta=u\Phi\). By locality, \(u\) commutes with
\(\mathcal A(B)\). Hence
\[
 ip\eta{x\eta}
 =\ip\Phi{u^*xu\Phi}
 =\varphi(x),\qquad x\in\mathcal A(B).
\]
On \(\mathcal A(B')\), the state of \(\eta\) is
\(u\varphi' u^*\). 
Thus \(\eta\) represents the prescribed
state $\varphi$ in \(B\) and satisfies the exterior domination hypothesis of
\cite[Thm.~3.5]{hollandsBekensteinBoundApproximately2026}.
The proof of their \cite[Lem.~2.6]{hollandsBekensteinBoundApproximately2026} gives
\[
    S(\eta\|\Omega)_{\mathcal A(B')}
     = S(u\varphi'u^* \| \omega')
 \leq \log(1+\varepsilon)\leq\varepsilon,
\]
where \(S(\eta\|\Omega)_{\mathcal N}\) denotes the Araki relative
entropy of the two vector states restricted to \(\mathcal N\).

For the entropy--energy estimate, work under the standing assumptions
of \cite[Sec.~3.1]{hollandsBekensteinBoundApproximately2026}. Suppose \(B\) is contained in
the tube \(I_R=W_{-R}\cap W_R'\). 
Let \(P\) be the generator of time translations. 
If the selected vector \(\eta\) lies in \(D(P)\) and
its vacuum relative entropies on \(\mathcal A(W_{-R})\) and
\(\mathcal A(W_R')\) are finite, \cite[Cor.~3.4]{hollandsBekensteinBoundApproximately2026} yields
\[
 S(\varphi\|\omega)
 \leq 2\pi R\,\ip\eta{P\eta}+\log(1+\varepsilon)
 \leq 2\pi R\,\ip\eta{P\eta}+\varepsilon .
\]
The domain and wedge-entropy hypotheses in this last step concern
\(\eta\) itself and require a separate argument for the chosen
representative.

\subsection{Embezzlement and heralded state transitions in bipartite systems}

Consider a bipartite quantum system described by commuting von Neumann algebras $A,B$ on a Hilbert space $\H$. 
We say that two unit vectors  $\Phi,\Psi\in \H$ are approximately equivalent under local unitaries (relative to $A,B$) if 
\begin{equation}
    \inf_{u_A\in \U(A),u_B\in \U(B)} \norm{u_Au_B\Phi - \Psi} =0.
\end{equation}

The following Lemma follows directly by applying Uhlmann's theorem \cite{uhlmannTransitionProbabilityState1976,albertiNoteTransitionProbability1983} twice, see, e.g., \cite[Sec.~6.3] {luijk_entanglement_2025}:
\begin{lemma}\label{lem:local-unitary-equivalence} For a pair of unit vectors $\Psi,\Phi\in \H$ let $\psi_{A/B},\varphi_{A/B}$ be the induced states on $A$ and $B$, respectively. 
If $A=B'$, the following are equivalent:
\begin{enumerate}
    \item approximate local unitary equivalence:
    $\inf_{u_A\in \U(A),u_B\in \U(B)} \norm{u_Au_B\Phi - \Psi} =0 $;
\item approximate unitary equivalence on $A$: $\inf_{u_A\in \U(A)}\norm{u_A \psi_A u_A^* - \varphi_A} = 0$;
\item approximate unitary equivalence on $B$: $\inf_{u_B\in \U(B)}\norm{u_B \psi_B u_B^* - \varphi_B} = 0$.
\end{enumerate}
\end{lemma}
In the remainder of this section we assume Haag duality, $A=B'$, unless specified otherwise.

By our main result, approximate unitary equivalence in norm can be strengthened to an approximate unitary equivalence in order.
Here, we work out the operational consequence in the bipartite system.

In quantum information theory, the natural interpretations of the state norm, relative entropy and order arise in the context of hypothesis testing (see for example \cite{mosonyiQuantumHypothesisTesting2015}).  The optimal constant appearing in the ordering of states is interpreted as a divergence measure and given by the max-relative entropy \cite{dattaMinMaxRelativeEntropies2009}.
Since factors that are not of type I can be interpreted as arising from entanglement to an environment described by the commutant, 
it is natural to ask whether there also exists an operational interpretation of the max-relative entropy (state order) in terms of bipartite quantum systems.

We show that in addition to the operational interpretation of $S_{\max}$ in terms of hypothesis testing, it also has an interpretation as (minus the logarithm of) the optimal probability with which the commutant can be used to perform a heralded state transition.
More precisely, consider two unit vectors $\Psi,\Phi \in \H$. 
We say that $M'$ can be used to transform a heralded state transition $\Phi \to \Psi$ with probability $p$ if there exist Kraus operators $k_1,k_2,\ldots,k_n \in M'$, i.e., operators with $\sum_i k_i^*k_i=1$,
such that
\begin{align}
   p = \sum_{i: k_i\Phi\propto \Psi} \ip{\Phi}{k_i^*k_i\Phi}.
\end{align}
If $p$ is achievable, then it is achievable with a binary instrument having only two Kraus operators: Let $I$ be the set of $i$'s such that $k_i\Phi = c_i\Psi$, with $c_i \in \CC$, so that 
$p = \sum_{i\in I} |c_i|^2$. Set $ k = \sum_{i\in I} c_i^* k_i /\sqrt{p} $. Then $k^* k \leq 1$ and 
\begin{align}
    k \Phi = \sqrt{p}\Psi. 
\end{align}
Thus $k$ defines a binary instrument that achieves probability $p$.
The state-transition is called heralded, because it can be realized by isometrically coupling the system of interest to an auxiliary system described by the Hilbert space $\CC^n$ via the isometry $v = \sum_i k_i \ox \ket{i}$, and a measurement of the auxiliary system in the given basis signals whether the state transition was succesful.
The finite-dimensional version of the following Lemma is Proposition 1 in \cite{dupuisSecureCertificationMixed2018} (see also \cite[Prop.~B.1]{metgerGeneralisedEntropyAccumulation2022}).

\begin{lemma}\label{lem:probability}
Let $M$ be a von Neumann algebra on $\H$ and let $\Psi,\Phi$ be unit vectors with marginals $\psi,\varphi$ on $M$.
\begin{equation}\label{eq:heralded}
    e^{-S_{\max}(\psi\|\varphi)} 
    = \max\big\{ 0 \le p \le 1 : \exists k' \in M',\ \norm{k'}\le 1,\ k'\Phi =p^{\frac{1}{2}}\Psi\}.
\end{equation}
\end{lemma}
\begin{proof}
    If $p,k'$ are as specified on the right-hand side of \eqref{eq:heralded}, then
    \begin{equation*}
        \varphi = \ip\Phi{(\placeholder)\Phi}|_{M} \ge \ip\Phi{(\placeholder)(k')^*k'\Phi}|_{M} =\ip{k'\Phi}{(\placeholder)k'\Phi} = p \psi,
    \end{equation*}
    so that $S_{\max}(\psi\|\varphi) \le -\log p $.
    Conversely, if $p\psi \le \varphi$, then 
    \begin{equation*}
        k_0': \overline{M\Phi} \to \overline{M\Psi},\qquad a\Phi \mapsto p^{\frac{1}{2}} a \Psi, \quad a\in M,
    \end{equation*}
    defines a linear contraction. 
    Extending it by zero, we get a contraction $k'$ on $\H$. 
    Since $\overline{M\Phi}$ is $M$-invariant and $k_0'a=ak_0'$, $a\in M$, we have $k'\in M'$. 
    Clearly, $k'\Phi=p^{\frac{1}{2}}\Psi$.
    Taking $p = e^{-S_{\max}(\psi\|\varphi)}$ finishes the proof.
\end{proof}

Consequently, in a bipartite system of factors $A,B=A'$ on a Hilbert space $\H$, approximate local unitary equivalence of unit vectors $\Psi,\Phi\in \H$ (see \cref{lem:local-unitary-equivalence}) implies 
that $\Psi$ can be reached from $\Phi$ with probability arbitrarily close to $1$ by applying a binary instrument to both $A$ and $B$:

\begin{corollary}\label{cor:bipartite}
Let the unit vectors $\Phi,\Psi\in\H$ be approximately  equivalent under local unitaries relative to $A,A'$. Then for every $\eps>0$, there
are Kraus operators $k\in A,k'\in A'$ such that 
\begin{equation}
    kk' \Phi = (1-\eps)^{\frac{1}{2}} \Psi.\label{eq:bipartite-state-transition}
\end{equation}
\end{corollary}
\begin{proof}
Choose a partial isometry $k=u_A \in A$ such that $u_A \varphi_A u_A^* \ge (1-\eps)\psi$ and apply the Lemma with $M=A$.
\end{proof}

In particular, in a bipartite system of type III$_1$ factors in Haag duality, this is true for any pair of unit vectors.

We now discuss an application to embezzlement of entanglement \cite{vandamUniversalEntanglementTransformations2003,van_luijk_embezzlement_2024,van_luijk_relativistic_2024}.
To do that we denote by $\Mat_{n}(\CC)$ the $n\times n$ matrices over $\CC$. 
As mentioned in the introduction, a unit vector $\Omega\in \H$ is embezzling relative to a von Neumann algebra $A$ and its commutant $A'=B$ if for any $n\in \NN$, any unit vector $\Psi\in \CC^n \otimes \CC^n$ and any $\eps>0$ there exist unitaries $u\in A\ox \Mat_{n}(\CC)\ox 1, v\in B\ox 1\ox \Mat_{n}(\CC)$ such that
\begin{align}
    \norm{uv (\Omega\ox \Phi_0) - \Omega\ox \Psi} < \eps,
\end{align}
where $\Phi_0 = \Phi_{0,A}\ox \Phi_{0,B} \in \CC^n \otimes \CC^n$ is an arbitrary product unit vector.  
Instead of norm approximation, we can ask whether a heralded state transition exists using a quantum instrument that performs the transformation $\Omega \ox \Phi_0 \to \Omega\ox \Psi$ exactly, but with probability less than unity.%
\footnote{On a separable Hilbert space, this cannot be improved to exact state transitions with success probability 1 for all $\Psi$. Indeed, every $\Psi$ for which this is possible contributes eigenvalues to the spectrum of $\Delta_\Omega$, giving uncountably many eigenvalues, which is impossible on a separable Hilbert space \cite{van_luijk_embezzlement_2024}. Nonetheless, an ultrapower construction gives examples where every $\Psi$ can be embezzled exactly \cite{van_luijk_embezzlement_2024}. }
Corollary~\ref{cor:bipartite} then shows that this is indeed possible and that the success probability can be chosen arbitrarily close to 1.
We note that embezzling states exist for all type $\III_{\lambda}$ factors with $\lambda > 0$. 
Thus, this application does not require type $\III_1$.

Corollary \ref{cor:bipartite}, and hence the application to embezzlement, generalizes to bipartite systems without Haag duality if a $\Phi$-preserving conditional expectation $A'\to B$ exists.
As shown in \cite{van_luijk_quantum_2026}, this is the case if and only if every ensemble decomposition $\sum_x \varphi_{A,x}=\varphi_A$ can be ``steered'' by $B$, i.e., is of the form $\varphi_{A,x}=\ip\Phi{(\placeholder) b_x\Phi}|_{A}$ for a measurement $\{b_x\}\subset B$, $b_x\ge0$, $\sum_x b_x=1$.

Indeed, suppose $E:A'\to B$ is a normal conditional expectation onto a subalgebra $B\subset A$ such that $\varphi_{A'}=\varphi_{B}\circ E$.
The key observation is that local unitary equivalence of $\Phi$ and $\Psi$ relative to $A,B$ also forces $\psi_{A'}=\psi_{B}\circ E$.
To see this, let $(u^{(n)}_{A},u^{(n)}_{B})_{n}$ be a sequence of local unitaries such that $\norm{u^{(n)}_{A}u^{(n)}_{B}\Phi-\Psi}\to0$. Then
\begin{align*}
    \ip{u^{(n)}_{A}u^{(n)}_{B}\Phi}{a'u^{(n)}_{A}u^{(n)}_{B}\Phi} & = \varphi_{A'}(u^{(n)*}_{B}a'u^{(n)}_{B}) = \varphi_{B}(E(u^{(n)*}_{B}a'u^{(n)}_{B})) \\
    & = \varphi_{B}(u^{(n)*}_{B}E(a)'u^{(n)}_{B})
\end{align*}
for all $a'\in A'$, and passing to the limit gives the claim.
By the monotonicity of $S_{\max}$, we have 
\begin{equation*}
    S_{\max}(\psi_B \| u_B\varphi_Bu_B) = S_{\max}(\psi_B\circ E\| (u_B\varphi_Bu_B^*)\circ E) = S_{\max}(\psi_{A'}\|u_B\varphi_{A'}u_B),
\end{equation*}
where we used the bimodule property of $E$ for $(u_B\varphi_Bu_B^*)\circ E= u_B(\varphi_B\circ E)u_B^*$.
We can apply Lemma \ref{lem:probability}, which gives a contraction $k\in A$ so that $u_B k \Phi = p^{\frac{1}{2}}\Psi$ with $p = e^{-S_{\max}(\psi_B\|u_B\varphi_B u_B)}$.
By Theorem~\ref{thm:main} and the assumption that $\varphi_B$ and $\psi_B$ are approximately unitarily equivalent, we can, for every $\eps>0$, choose $u_B$ so that $p>1-\eps$.

\subsection{Super-faithful states}

A state $\varphi$ on a von Neumann algebra $M$ is called
\emph{super-faithful} if every nonzero positive linear functional
$\psi$ with $\psi\leq\varphi$ is faithful. Here $\psi$ is not required
to be normalized. Takesaki introduced this notion and raised the
question of the existence of such states on nontrivial von Neumann
algebras \cite[Def.~3.7, Remark~3.8, and Sec.~6]{takesakiNonCommutativeIntegration2012a}.
We show that order transitivity for type $\mathrm{III}_1$ factors
implies their nonexistence, apart from the scalar algebra.

\begin{proposition} The only von Neumann algebra admitting a
super-faithful state is the scalar algebra $\CC\, 1$.
\end{proposition}
\begin{proof}
Suppose that $\varphi$ is a super-faithful state on
$M\ne\CC\, 1$. By \cite[Remark~3.8]{takesakiNonCommutativeIntegration2012a}, $\varphi$ is normal
and faithful, and $M$ is a type $\mathrm{III}_1$ factor.

Choose a projection $p\in M$ with $0<p<1$, put $q=1-p$, and define
\[
    \rho(x)=\varphi(pxp)+\varphi(qxq),\qquad x\in M.
\]
This is a faithful normal state. Indeed, $v=p-q$ is a self-adjoint
unitary and
\[
    \rho=\tfrac12\bigl(\varphi+
                   v\varphi v^* \bigr)
    \geq\tfrac12\varphi.
\]
The normal positive functional
\[
    \eta(x)=\varphi(pxp)
\]
satisfies
\[
    0\ne\eta\leq\rho,\qquad \eta(q)=0.
\]
In particular, $\eta$ is not faithful.

By order transitivity, there are a unitary $u\in M$ and a finite
$c>1$ such that
\[
    u \rho u^* \leq c\varphi.
\]
It follows that the nonzero normal positive functional
\[
    \theta=\tfrac1c u\eta u^*
\]
satisfies
\[
    0\ne\theta\leq
    \tfrac1c u \rho u^* \leq \varphi 
\]
However, $uqu^*$ is a nonzero projection and
\[
    \theta(uqu^*)=\tfrac1c\eta(q)=0.
\]
Thus $\theta$ is not faithful, contradicting the super-faithfulness
of $\varphi$. 
\end{proof}

\subsection{Relative entropy and the commutant supremum}

Let $M$ be a von Neumann algebra on a Hilbert space and let $\Phi$ and
$\Omega$ be cyclic and separating unit vectors. Write $S_M$ and $S_{M'}$
for the Araki relative entropies of $\Phi$ with respect to $\Omega$ on $M$
and $M'$, respectively. Set $L=-\log\Delta_\Omega$, where $\Delta_\Omega$
is the modular operator of $(M,\Omega)$.

For a positive self-adjoint operator $T$, let $q_T$ be its extended
quadratic form. Thus $q_T(\xi)=\|T^{\frac{1}{2}}\xi\|^2$ on the domain of
$T^{\frac{1}{2}}$ and $q_T(\xi)=+\infty$ elsewhere. For a self-adjoint $H$, let
$H_+$ and $H_-$ denote its positive and negative spectral parts. Set
$q_H(\xi)=q_{H_+}(\xi)-q_{H_-}(\xi)$ whenever either term is finite.

The following proposition extends equation (29) of \cite{hollandsBekensteinBoundApproximately2026} (see \cite[eq.~(2)]{hollandsBekensteinsBoundWave2026} for a standard subspace version). 

\begin{proposition}[Extended entropy balance formula.]
We have
\begin{equation}
  S(\Phi\Vert\Omega)_{M}+q_{L_-}(\Phi)=S(\Phi\Vert\Omega)_{M'} +q_{L_+}(\Phi)
  \qquad \mbox{in }[0,\infty].
  \label{eq:commutant-supremum-balance}
\end{equation}
If at least one relative entropy is finite, then $q_L(\Phi)$ is defined
and equals $S_M-S_{M'}$. If both are finite, both spectral parts of $L$
have finite quadratic forms at $\Phi$ and
\begin{equation}
    S(\Phi\|\Omega)_M-S(\Phi\|\Omega)_{M'} = \ip{\Phi}{-\log\Delta_\Omega\Phi}.
\end{equation}
\end{proposition}

\emph{Proof.}
We first compare spectral tails. For a self-adjoint $H$ with spectral
measure $E_H$ and a vector $\xi$, put
\[
  F_H(x)=E_H((x,\infty))\xi-\chi_{(-\infty,0)}(x)\xi,
\]
where $\chi$ is the indicator function. The spectral theorem and Tonelli's
theorem give
\[
  \int_0^\infty \|F_H(\pm x)\|^2\,dx=q_{H_\pm}(\xi).
\]
The distributional derivative of $F_H$ is
$\xi\delta_0-E_H(dx)\xi$. Thus, using the Fourier transform with kernel
$e^{itx}$, we have $it\widehat F_H(t)=(e^{itH}-1)\xi$. If
$\|(e^{itH}-e^{itG})\xi\|/|t|$ is square integrable in $t$, Plancherel's
theorem shows that $F_H-F_G$ is square integrable up to a constant.
Indeed, the difference between $\widehat F_H-\widehat F_G$ and the
square-integrable quotient $(e^{itH}-e^{itG})\xi/(it)$ is killed by
multiplication by $t$, so it is a multiple of $\delta_0$. Since both
tails tend to zero in norm at either end of the real line, the constant
vanishes. Restricting to either half-line now shows that $q_{H_\pm}(\xi)$
and $q_{G_\pm}(\xi)$ are finite together for each sign.

Put $A=-\log\Delta_{\Omega,\Phi}$ and
$B=-\log\Delta'_{\Omega,\Phi}$, with the prime denoting the relative
modular operator for $M'$. Then $q_A(\Phi)=S_M$ and $q_B(\Phi)=S_{M'}$.
The negative parts of $A$ and $B$ have finite forms at $\Phi$ because
$(\log x)_+\leq x$ and the squared norms of
$\Delta_{\Omega,\Phi}^{\frac{1}{2}}\Phi$ and
$(\Delta'_{\Omega,\Phi})^{\frac{1}{2}}\Phi$ are both one. The cocycle identity
(19) of Hollands and Longo gives $e^{itA}\Phi=e^{itL}e^{itB}\Phi$.
Consequently, if $S_{M'}<\infty$, then
\[
  \int_{-\infty}^{\infty}
    \frac{\|(e^{itL}-e^{itA})\Phi\|^2}{t^2}\,dt
  =\int_{-\infty}^{\infty}
    \frac{\|(1-e^{itB})\Phi\|^2}{t^2}\,dt
  =2\pi q_{|B|}(\Phi)<\infty.
\]
The last equality follows from the spectral theorem. Applying the tail
comparison to $L$ and $A$ gives $q_{L_-}(\Phi)<\infty$, and
$q_{L_+}(\Phi)<\infty$ if and only if $S_M<\infty$. The interchange of $M$
and $M'$ replaces $L$ by $-L$ and gives the corresponding conclusion when
$S_M<\infty$.

When both entropies are finite, the form of finiteness just proved allows us
to apply the original equation (29). If just one entropy is infinite, the
tail comparison gives $q_L(\Phi)=+\infty$ when $S_M=+\infty$ and
$q_L(\Phi)=-\infty$ when $S_{M'}=+\infty$. If both entropies are
infinite, both sides of (\ref{eq:commutant-supremum-balance}) are
$+\infty$.

For the following theorem, recall that we call two unit vectors $\Phi,\Omega\in\H$ approximately equivalent under local unitaries relative to $M$ and $M'$ if the induced states on $M$ and $M'$ are approximately unitary equivalent in norm (cp. \cref{lem:local-unitary-equivalence}).
In particular this is the case for all unit vectors if $M$ is a type $\III_1$ factor.

\begin{theorem}
[Commutant supremum formula]\label{thm:commutant-sup}
Suppose now that $\Phi,\Omega$ are approximately equivalent by local unitaries relative to $M$ and $M'$. Then
\begin{equation}
  S(\Phi\Vert\Omega)_M=  \sup_{v\in\mathcal U(M')} -(v\Phi, \log\Delta_\Omega v\Phi), 
  \label{eq:commutant-supremum}
\end{equation}
where $\mathcal U(M')$ is the unitary group of $M'$,   $-(v\Phi, \log\Delta_\Omega v\Phi)$ is here intended to be equal to $q_L(v\Phi)$,
 and the supremum is
taken over the defined extended values of the signed form.
\end{theorem}

\emph{Proof.}
Set $S_M = S(\Phi\Vert\Omega)_M$, $S_{M'} = S(\Phi\Vert\Omega)_{M'}$.
A unitary $v\in M'$ preserves the state of $\Phi$ on $M$. If $S_M$ is
finite, the extended balance applied to $v\Phi$ gives
\[
  q_L(v\Phi)=S_M-S(v\Phi\Vert\Omega)_{M'}\leq S_M.
\]
For the reverse bound, let $\varphi'$ and $\omega'$ be the states of
$\Phi$ and $\Omega$ on $M'$. 
Since $\Phi,\Omega$ are approximately local unitary equivalent, \cref{thm:main} implies that 
for every $\varepsilon>0$ there is $v\in\mathcal U(M')$ such that
\[
  v \varphi' v^*\leq (1+\varepsilon)\omega'.
\]
This upper order bound implies, by monotonicity in the second argument
and scaling of relative entropy, that
$S(v\Phi\Vert\Omega)_{M'}\leq\log(1+\varepsilon)$.
For finite $S_M$, the extended balance yields
$q_L(v\Phi)\geq S_M-\log(1+\varepsilon)$, and letting
$\varepsilon$ decrease to zero proves (\ref{eq:commutant-supremum}). If
$S_M=+\infty$, the same choice has finite commutant entropy and hence
$q_L(v\Phi)=+\infty$.

\null 

\paragraph{Contributions and assistance by large-language models (LLMs).} 
The first version of the proof of our main result for faithful states was generated by an LLM. 
We have simplified and generalized the proof to the present form. 
The applications have been worked out by the authors. 
The final document was entirely written by the authors.

\paragraph{Funding.} Research at Perimeter Institute and the University of Waterloo is supported in part by the Government of Canada through the Department of Innovation, Science and Economic Development and by the Province of Ontario through the Ministry of Colleges and Universities.

Funded by the European Union. Views and opinions expressed are, however, those of the authors only and do not necessarily reflect those of the European Union or the European Research Council Executive Agency. Neither the European Union nor the granting authority can be held responsible for them.
This work is supported by an 
ERC grant (ERC StG LargEnt, 101219447, \href{https://doi.org/10.3030/101219447}{DOI:10.3030/101219447}).

Funded by zukunft.niedersachsen, the joint science funding program of the Lower Saxony Ministry of Science and Culture and the Volkswagen Foundation.

\printbibliography

\end{document}